\documentclass{amsart}

\usepackage{amsmath,amsthm,amssymb,mathtools,enumitem}
\usepackage{amsfonts}
\usepackage{euscript}
\newcommand{\href}[2]{#2}

\def\C{{\mathbb C}}

\def\P{{\mathbb P}}

\def\phi{{\varphi}}

\def\deg{{\rm deg\,}} 

\def\dim{{\rm dim\,}} 
 
\def\Gal{{\rm Gal\,}}

\def\bp{\begin{proposition}}
\def\ep{\end{proposition}}

\def\bt{\begin{theorem}}
\def\et{\end{theorem}}
\def\br{\begin{remark}}
\def\er{\end{remark}}
\def\be{\begin{equation}}
\def\bee{\begin{equation*}}
\def\l{\label}

\def\ee{\end{equation}}
\def\eee{\end{equation*}}
\def\bl{\begin{lemma}}
\def\el{\end{lemma}}
\def\bc{\begin{corollary}}
\def\ec{\end{corollary}}

\def\bd{\begin{definition}}
\def\ed{\end{definition}}

\newtheorem{theorem}{Theorem}[section]
\newtheorem{lemma}[theorem]{Lemma}
\newtheorem{definition}[theorem]{Definition}
\newtheorem{corollary}[theorem]{Corollary}
\newtheorem{proposition}[theorem]{Proposition}
\newtheorem{problem}[theorem]{Problem}

\theoremstyle{definition}

\theoremstyle{definition}
\newtheorem{remark}[theorem]{Remark}
\def\bpr{\begin{problem}}
\def\epr{\end{problem}}

\DeclareMathOperator{\id}{id}

\mathtoolsset{showonlyrefs}
\newcommand{\PP}{\mathbb P}
\newcommand{\QQ}{\mathbb Q}
\newcommand{\ZZ}{\mathbb Z}
\newcommand{\Qbar}{\overline{\mathbb Q}}
\newcommand{\OO}{\mathcal O}
\newcommand{\hh}{\widehat h}
\newcommand{\dense}{\mathrm{dense}}
\newcommand{\grand}{\mathrm{grand}}
\usepackage{url}

\title[Grand orbits of endomorphisms of $(\mathbb P^1)^d$]{Grand orbits of endomorphisms of $(\mathbb P^1)^d$}

\author[F. Pakovich]{Fedor Pakovich}

\address{Department of Mathematics, Ben-Gurion University of the Negev,  Beer Sheva \newline 8410501, Israel}
\email{pakovich@math.bgu.ac.il}

\thanks{This research was supported by ISF Grant No. 1092/22.}
\date{}

\begin{document}

\begin{abstract}
Let $X$ be a smooth projective variety over a number field $K$,
and let $f:X\to X$ be an endomorphism defined over $K$.
Pasten and Silverman conjectured that if $X(K)$ contains a point
with Zariski dense forward $f$-orbit, then there are many such
orbits in the following sense: there exists a finite extension
$L/K$ such that every set of $L$-rational representatives for
the grand orbits of points in $X(L)$ with Zariski dense forward
$f$-orbit is itself Zariski dense in $X$. We show that for $X=(\PP^1_K)^d$ this conjecture already holds for $L=K$. Specifically, we prove that if $f$ has a $K$-rational
point with Zariski dense forward orbit, then for every proper closed
subset $Y\subsetneq X_{\Qbar}$ there is a $K$-rational point $P$ with
Zariski dense forward orbit such that no $K$-rational point in the
grand orbit of $P$ lies in $Y$.
\end{abstract}

\maketitle

\section{Introduction and main results}

Let $X$ be a projective variety over a number field $K$, and let
$f:X\to X$ be a morphism defined over $K$. The \emph{forward orbit}
of a point $P\in X(\Qbar)$ is the set 
\[
 \OO_f(P)=\{f^m(P):m\geq0\},
\]
where $f^0=\id$ and $f^m$ denotes the $m$th iterate of $f$.
We write
\[
 X_f^{\dense}(K)
 =\{P\in X(K):\OO_f(P)\text{ is Zariski dense in }X\}.
\]
Throughout the article, Zariski closures and closed subsets are taken
over $\Qbar$. In particular, a closed subset need not be defined
over $K$.

We say that two points $P,Q\in X(\Qbar)$ are \emph{grand-orbit equivalent}, and write  \linebreak $P\sim_f Q$, if
their forward orbits meet, i.e., if  
$$f^a(P)=f^b(Q)$$ for some integers $a,b\geq0.$ 
The equivalence classes are called \emph{grand orbits}. Note that since the forward orbits of two grand-orbit equivalent points
have a common tail, either both are Zariski dense or neither is. For
$P\in X(K)$, we denote by $\OO_f^{\grand}(P;K)$ the $K$-rational part of its grand orbit, that is,  
\[
 \OO_f^{\grand}(P;K)=\{Q\in X(K):Q\sim_f P\}.
\]

Pasten and Silverman conjectured that if $X$ is smooth and
$X_f^{\dense}(K)$ is non\-empty, then there is a finite extension
$L/K$ such that every set of $L$-rational representatives for
the grand orbits of points in $X_f^{\dense}(L)$ is Zariski
dense in $X$ \cite[Conjecture~1.3(c)]{PS}.
Here, by a set of representatives we mean a set obtained by choosing
exactly one point from each of the sets $\OO_f^{\grand}(P;L)$
as $P$ ranges over $X_f^{\dense}(L)$, with no restriction on
which point is chosen.
It is easy to see that, 
for a fixed $L$, the conclusion of the conjecture can be stated
equivalently as follows: for every proper
closed subset $Y\subsetneq X_{\Qbar}$, there is a point
$P\in X_f^{\dense}(L)$ such that no $L$-rational point in the
grand orbit of $P$ lies in $Y$, that is,
\[
 \OO_f^{\grand}(P;L)\cap Y=\varnothing.
\]

Pasten and Silverman proved this conjecture for linear endomorphisms
of projective space $\P^d$ and for endomorphisms of geometrically simple
abelian varieties \cite[Theorem~1.4(c)]{PS}.
For endomorphisms of $X=\P^d$ of degree at least two
with a Zariski dense orbit in $X(K)$, they showed that, after
a finite extension $L/K$, one can choose one point from each
grand orbit in $X(L)$, although not necessarily in
$X_f^{\dense}(L)$, so that the chosen points form a Zariski
dense set in $X$ \cite[Theorem~4.1(a)]{PS}.
For dominant endomorphisms of abelian varieties
\cite[Theorem~1.6]{LuAbelian} and of projective space
\cite[Theorem~1.3]{LuProjective}, Lu proved that, after a finite
extension $L/K$, every proper closed subset $Y\subsetneq X_{\Qbar}$
is disjoint from the 
$L$-rational grand orbit of some point $P\in X(L)$,
although again not necessarily in $X_f^{\dense}(L)$.  

In this paper, we prove the conjecture of Pasten and Silverman for endomorphisms of products of
projective lines, without extending the ground field. Specifically,  
our main
result is the following.

\begin{theorem}\label{thm:all-endomorphisms}
Let $K$ be a number field and $f$ a $K$-endomorphism of
$X=(\PP^1_K)^d$. If $X_f^{\dense}(K)$ is
nonempty, then for every proper closed subset $Y\subsetneq X_{\Qbar}$
there exists a point $P\in X_f^{\dense}(K)$ such that
$
 \OO_f^{\grand}(P;K)\cap Y=\varnothing.
$
\end{theorem}

The proof of Theorem~\ref{thm:all-endomorphisms} reduces to the case of 
endomorphisms of the form
\begin{equation}\label{eq:split}
 (x_1,\ldots,x_d)\longmapsto
 \bigl(A_1(x_1),\ldots,A_d(x_d)\bigr),
\end{equation}
where $A_1,\ldots,A_d\in K(z)$ are nonconstant rational functions.
We call such endomorphisms \emph{split} and write $f=(A_1,\ldots,A_d)$,
with $n_i=\deg A_i$.  
Despite the simple coordinatewise form of these maps, which generalize
classical one-dimensional dynamical systems, the arithmetic questions
arising from their iteration remain nontrivial. This makes split
endomorphisms a natural testing ground for  conjectures in
arithmetic dynamics. For a variety of examples, we refer the reader to
\cite{BGT,BGKTdml,GNanomalous,GNYsplit,MavSch,MSWilms,MS,Mimar,PakInv,ZhongPreimages}.

In proving Theorem~\ref{thm:all-endomorphisms}, we face three problems.
First, we need a condition for a $K$-rational point to have a Zariski
dense forward orbit. Second, we need a condition for the $K$-rational
grand orbit of a point to be disjoint from the prescribed closed
subset $Y$. Finally, we need a method for choosing a $K$-rational point that
satisfies both conditions.

For the first problem, we distinguish between maps of degree one
and the two types of maps of degree at least two, special and
non-special. Recall that a map of degree $n\ge2$ is called \emph{special} if it
is a Latt\`es map or is conjugate to $z^{\pm n}$
or $\pm T_n$, where $T_n$ is the $n$th Chebyshev polynomial. 
Our main result here concerns the case where all coordinate
maps are non-special and have degree at least two. In this
case, we give a sufficient condition for a point to have
Zariski dense forward orbit in terms of the canonical heights
of its coordinates, extending the diagonal criterion of
\cite{PakInv}.

For the second problem, we show that for a point to
lie outside $Y$, it suffices to choose the coordinates successively,
with the height of each coordinate sufficiently large in terms of
the heights of the preceding coordinates.
To solve the third problem, we start with a $K$-rational point whose
forward orbit is dense, and then vary the point while preserving
density so that  its $K$-rational grand orbit avoids $Y$.

The paper is organized as follows.
In Section~2 we review the basic properties of canonical heights
and recall how these heights transform under semiconjugacy.
In Section~3 we give a height criterion for an orbit to be Zariski
dense when all the $A_i$ are non-special.
Section~4 shows how to choose a positive integer whose canonical
height exceeds a given bound and avoids finitely many prescribed
geometric progressions with common integer ratio $r\ge2$. Section~5 gives a height criterion for a point to lie outside
a given proper closed subset.  
Section~6 shows how to replace a nonlinear coordinate $p_j$ of a point with a dense forward $f$-orbit by a value $u$ so that
the minimum canonical height in the $K$-rational grand orbit of $u$
under $A_j$ is arbitrarily large while the resulting point still has
a dense forward $f$-orbit.

Finally, in Section~7, we combine the preceding results to prove
Theorem~\ref{thm:all-endomorphisms}. We also obtain an extension of
a result, proved in \cite{PakInv} for diagonal split maps on
$\P^1\times\P^1$, by showing that if $f$ is split and all the $A_i$
are non-special and have degree at least two, then there is always
a point whose orbit is dense and which, in addition, has positive
integer coordinates (Theorem~\ref{thm:integer-points}).

\section{Heights and semiconjugacy}
Let $h$ denote the absolute logarithmic Weil height on
$\PP^1(\Qbar)$ (see, for example, \cite[Sections~3.1--3.2]{Sil}). In particular, $h(m)=\log m$ for every positive integer $m$, and
$h(\infty)=0$. 
We recall two properties of $h$ that we will use below.

The first is the functoriality of heights
(see \cite[Theorem~3.11]{Sil}), which states that for every
nonconstant rational function $R\in\Qbar(z)$, we have
\begin{equation}\label{eq:height-functoriality}
 h(R(x))=(\deg R)h(x)+O_R(1), \qquad x\in\PP^1(\Qbar),
\end{equation}
where the error is bounded independently of $x$.
The second is Northcott's theorem, which states that for any
number field $K$ and any $T>0$, the set
\[
 \{x\in\PP^1(K):h(x)\le T\}
\]
is finite (see \cite[Theorem~3.7]{Sil}).

For $A\in\Qbar(z)$ of degree $n\geq2$, the canonical height
associated to $A$ is defined by
\begin{equation}\label{eq:canonical}
 \hh_A(x)=\lim_{m\to\infty}n^{-m}h(A^m(x)),
 \qquad x\in\PP^1(\Qbar).
\end{equation}
For the general construction, see
\cite[Theorem 1.1 and Proposition 1.2]{CS}. 
We recall the properties
needed here (see \cite[Theorem 3.20]{Sil}).

The limit in \eqref{eq:canonical} exists for every $x\in\PP^1(\Qbar)$, and $\hh_{A^s}=\hh_A,$ $s\geq1.$
The function $\hh_A$ is nonnegative and satisfies the functional equation
\begin{equation}\label{eq:height-scaling}
 \hh_A(A(x))=n\hh_A(x).
\end{equation} 
Furthermore, there is a constant $c_A\geq0$, depending only on $A$, such that
\begin{equation}\label{eq:height-properties}
 |\hh_A(x)-h(x)|\leq c_A, 
 \qquad x\in\PP^1(\Qbar).
\end{equation}
Finally, $
 \hh_A(x)=0$ if and only if $x$ is $A$-preperiodic 
(see \cite[Theorem~3.22]{Sil}).

Let $A,B\in\Qbar(z)$ be rational maps. We recall that $B$ is
\emph{semiconjugate} to $A$ if there is a nonconstant rational map
$U\in\Qbar(z)$ such that the diagram
\[
\begin{array}{ccc}
 \PP^1 & \xrightarrow{\ B\ } & \PP^1 \\[2pt]
 {\scriptstyle U}\big\downarrow & & \big\downarrow{\scriptstyle U} \\[2pt]
 \PP^1 & \xrightarrow{\ A\ } & \PP^1
\end{array}
\]
commutes. Thus $U$ sends the forward $B$-orbit of $t$ to the forward
$A$-orbit of $U(t)$. Semiconjugacies play a central role in the
description of subvarieties of $(\PP^1)^d$ that are invariant under split endomorphisms.

The following lemma relates the canonical heights of semiconjugate and commuting 
maps \cite[Proposition 5.1]{PakInv}.

\begin{lemma}\label{lem:semiconj}
Let $A,B\in\Qbar(z)$ have degree at least two, and let $U$ be a
semiconjugacy from $B$ to $A$. Then  for every
$t\in\PP^1(\Qbar)$, the equality 
$
 \hh_A(U(t))=(\deg U)\hh_B(t)
$ holds.  In particular, if $U$ commutes with $A$, then
$\hh_A(U(t))=(\deg U)\hh_A(t)$.
\end{lemma}

\section{A height criterion for Zariski density of orbits}
\subsection{A density criterion for diagonal maps}
The purpose of this section is to obtain a usable sufficient condition
for a point of $(\PP^1)^d$ to have a Zariski dense orbit under a split
endomorphism. Namely, we generalize the criterion of \cite[Theorem~1.3]{PakInv}
for the diagonal map $(A,A)$ on $(\PP^1)^2$ to split maps
$(A_1,\ldots,A_d)$, where $A_i$ are non-special rational functions
of degree at least two. 

We recall that an irreducible closed subvariety $V\subseteq(\PP^1)^d$
is called \emph{invariant} under a map $f=(A_1,\ldots,A_d)$ if $f(V)=V$.
It is called \emph{periodic} if $f^s(V)=V$ for some $s\geq1$, and
\emph{preperiodic} if $f^a(V)$ is periodic for some $a\geq0$.
Equivalently, $V$ is preperiodic if it has only finitely many
distinct forward images.

Each coordinate projection of an irreducible curve
$C\subset(\PP^1)^2$ is either constant or surjective.
If the first projection is constant, then $C$ is a vertical
line \linebreak $\{a\}\times\PP^1$, which is periodic (respectively,
preperiodic) under $(A_1,A_2)$ if and only if $a$ is periodic
(respectively, preperiodic) under $A_1$.
Similarly, if the second projection is constant, then $C$ is
a horizontal line $\PP^1\times\{b\}$, with the analogous
relation between the periodicity or preperiodicity of $C$
under $(A_1,A_2)$ and that of $b$ under $A_2$.

For $n\geq2$, let $r(n)$ be the smallest integer $r\geq2$ such that
$n=r^k$ for some integer $k\geq1$. Explicitly, if
\[
 n=\prod_{\nu=1}^s p_\nu^{a_\nu}
\]
is the prime factorization of $n$, then
\[
 r(n)=\prod_{\nu=1}^s p_\nu^{a_\nu/g},
\]
where $g=\gcd(a_1,\ldots,a_s).$ 
Note that $r(n^m)=r(n)$ for every integer $m\geq1$.
For any integer $r\geq2$, we write
$$r^{\ZZ}=\{r^\ell:\ell\in\ZZ\}.$$

Let $K$ be a number field and let $A\in K(z)$ be non-special of
degree $n\geq2$. By \cite[Theorem~1.3]{PakInv}, if neither $x$
nor $y$ is preperiodic under $A$ and the $(A,A)$-orbit of a point 
$(x,y)\in(\PP^1(K))^2$ is not Zariski dense, then
\begin{equation}\label{eq:curve-height}
 \frac{\hh_A(y)}{\hh_A(x)}\in r(n)^{\ZZ}.
\end{equation}
In particular, \eqref{eq:curve-height} holds if $(x,y)$ lies on
an $(A,A)$-preperiodic curve and neither coordinate is preperiodic.

\subsection{A density criterion for pairs of maps}

Let $A_1,A_2\in\Qbar(z)$ be non-special rational functions of degree
at least two. By \cite[Theorem~4.1 and Remark~4.3]{PakInv}, every
irreducible $(A_1,A_2)$-invariant curve with nonconstant coordinate
projections admits a parametrization
\[
 t\longmapsto (U_1(t),U_2(t)),
\]
where $U_1,U_2$ are nonconstant rational functions over $\Qbar$ such that the diagram 
\[
\begin{array}{ccc}
 (\PP^1)^2 & \xrightarrow{\ (B,B)\ } & (\PP^1)^2 \\[2pt]
 {\scriptstyle (U_1,U_2)}\big\downarrow & &
 \big\downarrow{\scriptstyle (U_1,U_2)} \\[2pt]
 (\PP^1)^2 & \xrightarrow{\ (A_1,A_2)\ } & (\PP^1)^2
\end{array}
\]
commutes for some rational map $B\in\Qbar(z)$. Conversely, whenever this diagram commutes, the curve parametrized by
$t\mapsto(U_1(t),U_2(t))$ is obviously $(A_1,A_2)$-invariant.

\begin{theorem}
\label{prop:mixed-curves}
Let $A_1,A_2\in\Qbar(z)$ be non-special rational maps of degrees \linebreak 
$n_1,n_2\geq2$, respectively.
\begin{enumerate}[label=\textup{(\roman*)},leftmargin=2.5em]
\item If $n_1\ne n_2$, there is no irreducible
$(A_1,A_2)$-preperiodic curve in $(\PP^1)^2$ with nonconstant coordinate
projections.

\item If $n_1=n_2=n$ and at least one such curve exists, then there is a positive rational number $\gamma_{12}$ such that for
every such curve $C$ and every $(x,y)\in C(\Qbar)$ with
$\hh_{A_1}(x)>0$ and $\hh_{A_2}(y)>0$, we have 
\[
 \frac{\hh_{A_2}(y)}{\hh_{A_1}(x)}
 \in \gamma_{12}\,r(n)^{\ZZ}.
\]
\end{enumerate}
\end{theorem}

\noindent{\it Proof.}
Write $F=(A_1,A_2)$. Suppose that there exists an irreducible
$F$-preperiodic curve with both coordinate projections nonconstant.
Then some forward image of this curve is a periodic curve $C_0$, and
both projections of $C_0$ are still nonconstant. Fix such a curve
$C_0$ and choose $s\geq1$ such that $F^s(C_0)=C_0$.

Since $A_1$ and $A_2$ are non-special, their iterates $A_1^s$ and
$A_2^s$ are also non-special (see e.g., \cite[Lemma~2.12]{PakFin}). Applying
the parametrization above to the $F^s$-invariant curve $C_0$, we
obtain nonconstant rational functions $U_1,U_2,B\in\Qbar(z)$ such that
$t\mapsto(U_1(t),U_2(t))$ parametrizes $C_0$ and
\begin{equation}\label{eq:normalization}
 A_1^s\circ U_1=U_1\circ B,\qquad
 A_2^s\circ U_2=U_2\circ B.
\end{equation}
Taking degrees gives $$n_1^s=\deg B=n_2^s.$$ Hence $n_1=n_2$. 
Set $n=n_1=n_2$, $$\gamma_{12}=\deg U_2/\deg U_1,$$ and $$\pi(u,v)=(U_1(u),U_2(v)).$$ 

Now let $C$ be an arbitrary irreducible $F$-preperiodic curve with both coordinate
projections nonconstant. Assume that a point  $(x,y)\in C(\Qbar)$ satisfies 
$\hh_{A_1}(x)>0$ and $\hh_{A_2}(y)>0$, and choose a point 
$(u,v)\in(\PP^1)^2(\Qbar)$ with $\pi(u,v)=(x,y)$. 
We claim that the $(B,B)$-orbit of $(u,v)$ is not Zariski dense.  
Indeed, for every $m\ge0$ we have
\[
 \pi(B^m(u),B^m(v))=F^{sm}(x,y)\in F^{sm}(C).
\]
Since $C$ is $F$-preperiodic, only finitely many distinct
curves $F^{sm}(C)$ occur. Their union $Z$ is therefore a proper closed
subset of $(\PP^1)^2$. The orbit of $(u,v)$ lies in $\pi^{-1}(Z)$,
which is closed and proper because $\pi$ is surjective. 

By Lemma~\ref{lem:semiconj} and the identity
$$\hh_{A_i^s}=\hh_{A_i},$$ we have
\[
 \hh_{A_1}(x)=(\deg U_1)\hh_B(u),\qquad
 \hh_{A_2}(y)=(\deg U_2)\hh_B(v).
\]
Thus $\hh_B(u)$ and $\hh_B(v)$ are positive. 
Since $A_1^s$ and $A_2^s$ are non-special, it follows from
\eqref{eq:normalization} and \cite[Corollary~4.3]{MilnorLattes}
that $B$ is also non-special. As the $(B,B)$-orbit
of $(u,v)$ is not dense, we may therefore apply \eqref{eq:curve-height} over
a number field containing $u$, $v$, and the coefficients of $B$. 
As $\deg B=n^s$ and $r(n^s)=r(n)$, we obtain
$$
 \frac{\hh_{A_2}(y)}{\hh_{A_1}(x)}
 =\frac{\deg U_2}{\deg U_1}\,\frac{\hh_B(v)}{\hh_B(u)}
 \in \gamma_{12}\,r(n)^{\ZZ}. \eqno{\Box} 
$$

\subsection{A density criterion in arbitrary dimension}

To apply the preceding results in higher dimensions, we use
the following consequence of \cite[Lemma~4.2]{BGT}, whose proof relies
on the description of invariant subvarieties in \cite{Med07,MS}. 

For a nonempty subset $I\subseteq\{1,\ldots,d\}$, write $(\PP^1)^I$
for the product of the coordinate factors indexed by $I$, and put
$f_I=(A_i)_{i\in I}$.

\begin{lemma}\label{lem:product-curves}
Let $f=(A_1,\ldots,A_d)$, where $A_1,\ldots,A_d\in\Qbar(z)$
are non-special rational maps of degree at least two. For every
irreducible $f$-periodic subvariety $V\subseteq(\PP^1)^d$ with
dominant coordinate projections, there is a partition
\[
 \{1,\ldots,d\}=I_1\sqcup\cdots\sqcup I_r,
 \qquad r=\dim V,
\]
such that
\[
 V=C_1\times\cdots\times C_r,
\]
where each $C_j\subseteq(\PP^1)^{I_j}$ is an irreducible
$f_{I_j}$-periodic curve with dominant coordinate projections. 
\end{lemma}

The following is a version of \cite[Lemma~7.20]{MS} in which
we assume that the endomorphism is finite and obtain an
irreducible periodic subvariety instead of a possibly reducible
invariant one. We include the short proof for completeness.

\begin{lemma}\label{lem:closure}
Let $g:Z\to Z$ be a finite endomorphism of an irreducible variety
over $\Qbar$, and let $P\in Z(\Qbar)$. If the forward orbit of $P$
is not Zariski dense in $Z$, then some iterate of $P$ lies on a
proper irreducible $g$-periodic subvariety of $Z$.
\end{lemma}
\begin{proof}
For each $m\ge0$, put
\[
 Y_m=\overline{\{g^n(P):n\ge m\}}.
\]
Since the forward orbit of $P$ is not Zariski dense in $Z$,
each $Y_m$ is a proper closed subset of $Z$. By Noetherianity,
the descending chain
\[
 Y_0\supseteq Y_1\supseteq Y_2\supseteq\cdots
\]
stabilizes. Since $g$ is finite, it is closed, and hence
$g(Y_m)=Y_{m+1}$ for every \linebreak $m\ge0$. Thus, for sufficiently
large $m$, we have $g(Y_m)=Y_m$, so that $g$ permutes the
irreducible components of $Y_m$. Consequently, every such
component is $g$-periodic, and one of them contains $g^m(P)$.
\end{proof}

The following result gives a sufficient condition for a point to have
a Zariski dense forward orbit.

\begin{theorem}\label{prop:density}
Let $f=(A_1,\ldots,A_d)$, where $A_i\in\Qbar(z)$
are non-special rational maps of degrees $n_i\ge2$, and $d\ge2$.
Assume that $P=(p_1,\ldots,p_d)\in(\PP^1)^d(\Qbar)$ satisfies 
$\hh_{A_i}(p_i)>0$ for every $i$. Then $P$ has Zariski dense
$f$-orbit in $(\PP^1)^d$ if and only if, for every $i<j$,
the pair $(p_i,p_j)$ has Zariski dense $(A_i,A_j)$-orbit
in $(\PP^1)^2$.
Furthermore, if $\mathcal I$ is the set of unordered pairs $\{i,j\}$, $i\ne j$,
for which there exists an irreducible $(A_i,A_j)$-preperiodic
curve with both projections nonconstant, then there are positive rational
numbers $\gamma_{ij}$ depending only on $A_i$ and $A_j$ such that
$P$ has Zariski dense $f$-orbit whenever, for every
$\{i,j\}\in\mathcal I$ with $i<j$, we have
\begin{equation}\label{eq:forbidden}
 \frac{\hh_{A_j}(p_j)}{\hh_{A_i}(p_i)}
 \notin \gamma_{ij}\,r(n_i)^{\ZZ}.
\end{equation}
\end{theorem} 
\begin{proof} 
If $P$ has dense $f$-orbit, then every pair $(p_i,p_j)$ has dense
$(A_i,A_j)$-orbit by projection. Conversely, suppose that the
$f$-orbit of $P$ is not dense. By Lemma~\ref{lem:closure}, some
iterate $f^k(P)$ lies on a proper irreducible $f$-periodic
subvariety $V$. Moreover, the projection of $V$ onto each coordinate line
is surjective. Indeed, if its $i$th projection were a single point,
that point would be periodic under $A_i$. Since it is $A_i^k(p_i)$,
this would make $p_i$ preperiodic, contrary to $\hh_{A_i}(p_i)>0$.

By Lemma~\ref{lem:product-curves}, $V$ is a product of periodic
curves on disjoint groups of coordinates. If every group consisted
of a single coordinate, then $V$ would be all of $(\PP^1)^d$.
Thus some group contains two indices $i<j$. The projection of $V$
onto these two coordinates is an irreducible $(A_i,A_j)$-periodic
curve $C$ with both projections nonconstant. Since
$
 (A_i^k(p_i),A_j^k(p_j))\in C,
$
the tail of the orbit of $(p_i,p_j)$ lies in the union of the
finitely many forward images of $C$. Hence this pair does not have
dense orbit. This proves the equivalence.

For each $\{i,j\}\in\mathcal I$ with $i<j$, take $\gamma_{ij}$
to be a constant given by Theorem~\ref{prop:mixed-curves} for
the pair $(A_i,A_j)$. If the orbit of $P$ is not dense, the preceding argument shows that
some iterate of a pair $(p_i,p_j)$ with $i<j$ lies on an
$(A_i,A_j)$-periodic curve with both coordinate projections
nonconstant.  Hence $\{i,j\}\in\mathcal I$. By the same
theorem, $n_i=n_j$ and \eqref{eq:forbidden} fails at this iterate.
Since the degrees are equal, iteration preserves the ratio of the two
canonical heights. Thus \eqref{eq:forbidden} also fails at $(p_i,p_j)$.
\end{proof}

We shall also use Theorem~\ref{prop:density} for $d=1$. In this case
the conditions involving pairs of indices are vacuous, and the theorem
reduces to the elementary observation that a point of positive canonical
height has an infinite and hence Zariski dense forward orbit in $\PP^1$.

\section{Separating canonical heights of integers}

We use the following lemma in the proofs of
Theorems~\ref{prop:replace-coordinate} and~\ref{thm:integer-points}.
In particular, it allows us to choose positive integer coordinates
whose canonical heights satisfy the criterion of Theorem~\ref{prop:density}.

\begin{lemma}\label{cor:avoid-classes}
Let $A\in K(z)$ have degree at least two, let $r\geq2$ be an
integer, and let $S$ be a finite set of positive real numbers.
For every $B>0$ there is a positive integer $a$ such that
\begin{equation} \label{eq} 
 \hh_A(a)>B
 \qquad\text{and}\qquad
 \hh_A(a)\notin\bigcup_{u\in S}u r^{\ZZ}.
\end{equation} 
\end{lemma}

\noindent{\it Proof.} 
Put $N=|S|+1$. To prove the lemma, it suffices to find positive
integers $a_1,\ldots,a_N$ such that
\[
 B<\hh_A(a_1)<\cdots<\hh_A(a_N)<2\hh_A(a_1).
\]
Indeed, each set $u r^{\ZZ}$ contains at most one of these heights,
since the ratio of the larger to the smaller of two distinct positive
elements of $u r^{\ZZ}$ is at least $r\geq2$. Hence at least one of $a_1,\ldots,a_N$ satisfies \eqref{eq}.

Let $c_A$ be the constant in \eqref{eq:height-properties}, and
choose a positive integer $M$ with
\[
 \log M>\max\{B+c_A,\,3c_A\}.
\]
Consider the $N$ integers $M^N,M^{N+1},\ldots,M^{2N-1}$.
Since $h(M^j)=j\log M$, it follows from \eqref{eq:height-properties}
that
\[
 j\log M-c_A\leq\hh_A(M^j)\leq j\log M+c_A.
\]
In particular, $$\hh_A(M^N)\geq N\log M-c_A\geq  \log M-c_A>B.$$

Furthermore, the heights are strictly increasing, since
$\log M>2c_A$ gives
\[
 \hh_A(M^j)
 \leq j\log M+c_A
 < (j+1)\log M-c_A
 \leq \hh_A(M^{j+1}).
\]
Finally, since $\log M>3c_A$, we have
$$
 \hh_A(M^{2N-1})
 \leq (2N-1)\log M+c_A
 < 2(N\log M-c_A)
 \leq 2\hh_A(M^N). \eqno{\Box}
$$

\section{Height estimates and hypersurface avoidance}\label{sec:local-avoidance} 
In this section, we show that a point of $(\PP^1)^n$ lies
outside a given proper closed subset if the height of each
coordinate is sufficiently large in terms of the heights
of the preceding coordinates.

On the $i$th factor of $(\PP^1)^n$ we use homogeneous coordinates
$[X_i:Y_i]$. By a form on $(\PP^1)^n$ we mean a polynomial over $\Qbar$
that is homogeneous in $X_i,Y_i$ for each $i$. To evaluate a form
at a point, we use the representative $[a:1]$ for a finite
coordinate and $[1:0]$ for $\infty$. 
Let $F$ be a form of degree $D$ in the coordinates
$X_n,Y_n$ of the last factor. Write
\[
 F=\sum_{k=0}^{D}G_k X_n^kY_n^{D-k},
\]
where the $G_k$ are forms on the first $n-1$ factors. 

We will use the following elementary height estimate
(cf.~\cite[Proposition~7.6]{GNanomalous}).

\begin{lemma}\label{lem:specialized-root}
There are positive constants $c_1,c_2$, depending only on $F$,
such that every $q=(q_1,\ldots,q_n)\in(\PP^1)^n(\Qbar)$
with $F(q)=0$ and $G_k(q_1,\ldots,q_{n-1})\ne0$ for some
$0\le k\le D$ satisfies
\[
 h(q_n)\le c_1\sum_{i<n}h(q_i)+c_2.
\]
\end{lemma}

\begin{proof}
We may assume that $q_n$ is finite, since $h(\infty)=0$.
Recall that for any $a,b\in\Qbar$ we have
\begin{equation}\label{eq:elementary-heights}
 h(ab)\le h(a)+h(b),\qquad
 h(a+b)\le h(a)+h(b)+\log 2,
\end{equation}
and $h(1/a)=h(a)$ whenever $a\ne0$.
Writing
\[
 \sum_{k=0}^s a_kx^k
 =a_0+x\sum_{k=1}^s a_kx^{k-1},
\]
we obtain by induction on $s$ that
\[
 h\left(\sum_{k=0}^s a_kx^k\right)
 \le s h(x)+\sum_{k=0}^s h(a_k)+s\log 2.
\]

Put $$g_k=G_k(q_1,\ldots,q_{n-1}), \qquad 0\le k\le D,$$ and let $m$ be the
largest index for which $g_m\ne0$.
Since $F(q)=0$, we have $m\ge1$ and
\[
 q_n^m=-\frac{1}{g_m}\sum_{k=0}^{m-1}g_kq_n^k.
\]
Therefore,
\[
 mh(q_n)\le h(g_m)+h\left(\sum_{k=0}^{m-1}g_kq_n^k\right)\le 
 (m-1)h(q_n)+\sum_{k=0}^m h(g_k)
 +(m-1)\log 2,
\]
implying that
\[
 h(q_n)\le \sum_{k=0}^D h(g_k)+(D-1)\log 2.
\]
Applying \eqref{eq:elementary-heights} repeatedly to the
monomial expansion of each $G_k$, we obtain
\[
 h(g_k)\le C_1\sum_{i<n}h(q_i)+C_2,
 \qquad 0\le k\le D,
\]
where $C_1,C_2$ depend only on $F$.
This completes the proof.
\end{proof}

It follows from Lemma~\ref{lem:specialized-root} that if the
binary form $F(q_1,\ldots,q_{n-1},X_n,Y_n)$ is nonzero and
\[
 h(q_n)>c_1\sum_{i<n}h(q_i)+c_2,
\]
then $F(q_1,\ldots,q_n)\ne0$.
If the binary form vanishes identically, we use a nonzero
coefficient form of $F$ to obtain a height bound for an earlier
coordinate, as explained below.

Given a nonzero form $F$ on $(\PP^1)^d$, set $F_d=F$.
For $j=d,\ldots,1$, suppose that a nonzero form $F_j$
has already been defined. Write
\[
 F_j=\sum_{k=0}^{e_j}G_k X_j^kY_j^{e_j-k},
\]
and let $F_{j-1}$ be the coefficient $G_k$ with the largest
index $k$ for which $G_k\not\equiv0$. Thus $F_{j-1}$ is a nonzero form on
the first $j-1$ factors, and $F_0$ is a nonzero scalar. 

Note that if $F(q)=0$, then the sequence
\[
 F_0,\ F_1(q_1),\ \ldots,\ F_d(q_1,\ldots,q_d)
\]
starts with a nonzero value and ends in zero. Hence there is an index $j$ for which $F_{j-1}(q_1,\ldots,q_{j-1})\ne0$
and $F_j(q_1,\ldots,q_j)=0$. The next lemma bounds
the height of $q_j$ at any such index.

\begin{lemma}\label{lem:polynomial}
There is a constant $C\ge1$, depending only on $F$, such that
for every $q=(q_1,\ldots,q_d)\in(\PP^1)^d(\Qbar)$ and every
$j,$ $1\le j\le d$, satisfying
\[
 F_{j-1}(q_1,\ldots,q_{j-1})\ne0
 \quad\text{and}\quad
 F_j(q_1,\ldots,q_j)=0,
\]
one has
\begin{equation}\label{eq:polynomial-root-bound}
 h(q_j)\le C\left(1+\sum_{i<j}h(q_i)\right).
\end{equation}
In particular, if $$h(q_j)>C(1+\sum_{i<j}h(q_i))$$ for every $j$, $1\le j\le d$, 
then $F(q_1,\ldots,q_d)\ne0$.
\end{lemma}

\begin{proof} 
Since $F_{j-1}(q_1,\ldots,q_{j-1})\ne0$, the binary form
$
 F_j(q_1,\ldots,q_{j-1},X_j,Y_j)
$
is not identically zero. Lemma~\ref{lem:specialized-root}
therefore applies to $F_j$ at $(q_1,\ldots,q_j)$ and gives
\[
 h(q_j)\le c_{1,j}\sum_{i<j}h(q_i)+c_{2,j},
\]
where $c_{1,j}$ and $c_{2,j}$ depend only on $F_j$. Since the
finitely many forms $F_j$ are determined by $F$, we may choose
a single $C\ge1$ bounding all these constants. This proves
\eqref{eq:polynomial-root-bound}. The final assertion follows by applying the bound at the first
vanishing index, which, as observed before the lemma, exists
whenever $F(q)=0$.
\end{proof}

Let $Y\subsetneq(\PP^1)^{s+r}$ be a proper closed subset, where
$s\ge0$ and $r\ge1$. We now apply Lemma~\ref{lem:polynomial}
to a form vanishing on $Y$. Write a point as $(x,u_1,\ldots,u_r)$,
where $x=(x_1,\ldots,x_s)$. In our application, the first $s$
factors correspond to coordinate maps of degree one, so we keep
the ordinary heights $h(x_\ell)$ on these factors. On the remaining
$r$ factors, we express the estimate in terms of the canonical
heights of the corresponding maps $A_1,\ldots,A_r$ of degree at
least two.

\begin{theorem}\label{lem:height-avoid}
Let $Y\subsetneq(\PP^1)^{s+r}$ be a proper closed subset, with
$s\ge0$ and $r\ge1$, and let $A_1,\ldots,A_r\in\Qbar(z)$ be
rational maps of degree at least two.

\begin{enumerate}[label=\textup{(\roman*)},leftmargin=2.5em]
\item If $s\ge1$, there exist a constant $C\ge1$ and a nonzero form
$F_0$ on $(\PP^1)^s$ such that, for every $x=(x_1,\ldots,x_s)$
with $F_0(x)\ne0$, the point $(x,u_1,\ldots,u_r)$ lies outside
$Y$ whenever
\[
 \hh_{A_j}(u_j)>
 C\left(1+\sum_{\ell=1}^{s}h(x_\ell)
          +\sum_{i<j}\hh_{A_i}(u_i)\right),
 \qquad 1\le j\le r.
\]

\item If $s=0$, there exists a constant $C\ge1$ such that
$(u_1,\ldots,u_r)$ lies outside $Y$ whenever
\[
 \hh_{A_j}(u_j)>
 C\left(1+\sum_{i<j}\hh_{A_i}(u_i)\right),
 \qquad 1\le j\le r.
\]
\end{enumerate}
\end{theorem}

\begin{proof}
Choose a nonzero form $F_r$ vanishing on $Y$. We repeat the construction preceding Lemma~\ref{lem:polynomial}
with $r$ in place of $d$, working only with the last $r$ factors. Thus we obtain nonzero forms
$F_j$ in $x,u_1,\ldots,u_j$, $0\le j\le r$, with $F_0$
depending only on $x$.

Suppose that $F_{j-1}(x,u_1,\ldots,u_{j-1})\ne0$ and
$F_j(x,u_1,\ldots,u_j)=0$. 
Then Lem\-ma~\ref{lem:polynomial}, applied to the form $F_r$ on
$(\PP^1)^{s+r}$ and the index $s+j$, gives 
\[
 h(u_j)\le C_0\left(1+\sum_{\ell=1}^{s}h(x_\ell)
                       +\sum_{i<j}h(u_i)\right),
\]
where $C_0$ depends only on $F_r$.

By \eqref{eq:height-properties}, we may choose $c\ge0$ such that
\[
 |\hh_{A_i}(t)-h(t)|\le c,
 \qquad 1\le i\le r,\qquad t\in\PP^1(\Qbar).
\]
Thus
\[
\begin{aligned}
 \hh_{A_j}(u_j)
 &\le h(u_j)+c \\
 &\le C_0\left(1+\sum_{\ell=1}^{s}h(x_\ell)
                 +\sum_{i<j}h(u_i)\right)+c \\
 &\le C_0\left(1+\sum_{\ell=1}^{s}h(x_\ell)
                 +\sum_{i<j}\hh_{A_i}(u_i)\right)
       +C_0(j-1)c+c.
\end{aligned}
\]
 Since $j\le r$, the additive error is uniformly bounded. The constant
term in parentheses allows us to absorb this error by increasing
$C_0$ to a single constant $C\ge1$. Thus, for every such $j$, 
\[
 \hh_{A_j}(u_j)\le
 C\left(1+\sum_{\ell=1}^{s}h(x_\ell)
          +\sum_{i<j}\hh_{A_i}(u_i)\right).
\]

Suppose that $F_0(x)\ne0$ and $(x,u_1,\ldots,u_r)\in Y$.
Since $F_r(x,u_1,\ldots,u_r)=0$, there is an index $j$ such that
$F_{j-1}(x,u_1,\ldots,u_{j-1})\ne0$ and
$F_j(x,u_1,\ldots,u_j)=0$. At this index the bound just proved
contradicts the strict inequality in the statement.

Finally, when $s=0$, the coefficient construction ends with a nonzero scalar, so the same argument gives \textup{(ii)}.
\end{proof}

To apply Theorem~\ref{lem:height-avoid} to each $K$-rational point
in the grand orbit of $P$, we use the following lemma, which allows
us to choose the degree-one coordinates of $P$ so that $F_0$ remains
nonzero under forward and backward iteration.

\begin{lemma}\label{lem:linear-avoid}
Let $\mu_1,\ldots,\mu_s\in K(z)$ be M\"obius transformations of
infinite order, and let $F_0$ be a nonzero form on $(\PP^1)^s$.
Then there exist $x_1,\ldots,x_s\in\QQ$ such that
$\mu_i(x_i)\ne x_i$ for every $i,$ $1\le i\le s$, and
\[
 F_0\bigl(\mu_1^m(x_1),\ldots,\mu_s^m(x_s)\bigr)\ne0
 \qquad\text{for every }m\in\ZZ.
\]
\end{lemma}

\begin{proof}
If $\mu_i$ has two fixed points, choose a M\"obius transformation
$z_i$ over $\Qbar$ sending them to $0$ and $\infty$. Then
\[
 (z_i\circ\mu_i\circ z_i^{-1})(z)=b_i z,
\]
where $b_i$ has infinite order in $\C^\times$. If $\mu_i$ has only one fixed point, send it to $\infty$.
In this coordinate $\mu_i$ is a translation by a nonzero constant,
so we may rescale the coordinate to obtain
\[
 (z_i\circ\mu_i\circ z_i^{-1})(z)=z+1.
\]
Choose a finite Galois extension $L/\QQ$ containing $K$ and the
coefficients of $F_0$ and of all the transformations $z_i$. 
Choose a rational prime $p$ that splits completely in $L$ and
at which every $b_i$ is a unit. Such a prime exists since
infinitely many primes split completely in $L$
\cite[Corollary~8.32]{MilneANT}, and only finitely many are
excluded by the unit condition. Fix a place of $L$ above $p$
and write $v$ for its valuation, normalized by $v(p)=1$.
Since $p$ splits completely in $L$, the completion of $L$ at this
place is $\QQ_p$. Thus each $z_i$ acts as a homeomorphism of
$\PP^1(\QQ_p)$, so $z_i(\QQ)$ is dense in $\PP^1(\QQ_p)$.

Substituting the inverse coordinate changes into $F_0$ in homogeneous
coordinates and then dehomogenizing, we obtain the equation
$F(z_1,\ldots,z_s)=0$, where
\be \l{fu} 
 F(z_1,\ldots,z_s)=\sum_\nu c_\nu z_1^{\nu_1}\cdots z_s^{\nu_s}
\ee
is a nonzero polynomial over $L$.
Since both $\mu_i$ and its inverse are affine in the $z_i$-coordinate,
choosing all the $z_i(x_i)$ finite keeps every iterate in the chart
where the equation $F_0=0$ is given by $F=0$. It therefore suffices
to choose 
$x_1,\ldots,x_s\in\QQ$ such that all the $z_i(x_i)$ are finite and nonzero and 
\begin{equation}\label{imp} F\bigl(z_1(\mu_1^m(x_1)),\ldots,z_s(\mu_s^m(x_s))\bigr)\ne0
 \qquad\text{for every }m\in\ZZ.  
\end{equation}
 The first two conditions
ensure that $\mu_i(x_i)\ne x_i$ for every $i$, since multiplication
by $b_i\ne1$ fixes only $0$ and $\infty$, and translation by $1$
fixes only $\infty$.

We first choose the $x_i$ so that the terms of $F$ at
$(z_1(x_1),\ldots,z_s(x_s))$ have distinct valuations, implying    $F_0(x_1,\ldots,x_s)\ne0$ (cf.~\cite[proof of Theorem~4.1(c)]{PS}). Observe that if there is a positive integer $N$ such that
\begin{equation}\label{sth} 
    v(z_i(x_i))=-N^i 
\end{equation}for every $i$, then the term in \eqref{fu} with exponent
vector $\nu$ has valuation
\[
 v(c_\nu)-\sum_{i=1}^s \nu_i N^i.
\]
For two distinct exponent vectors $\nu$ and $\nu'$, equality
of these valuations would give
\[
 \sum_{i=1}^s(\nu_i-\nu'_i)N^i=v(c_\nu)-v(c_{\nu'}).
\]
The left-hand side is a nonconstant polynomial in $N$, since
$\nu_i\ne\nu'_i$ for some $i$. Each pair therefore rules out
only finitely many values of $N$. Since $F$ has finitely many
terms, we can choose a positive integer $N$ for which all the
valuations are distinct.
Since the elements of valuation $-N^i$ form a nonempty open
subset of $\QQ_p$ and $z_i(\QQ)$ is dense in $\PP^1(\QQ_p)$,
we can choose $x_i\in\QQ$ satisfying \eqref{sth} for every $i$.

We now claim that in fact 
\[
 v\bigl(z_i(\mu_i^m(x_i))\bigr)=-N^i
\]
for every $m\in\ZZ$, implying \eqref{imp}. 
Indeed, in the multiplicative case we have
$$z_i(\mu_i^m(x_i))=b_i^m z_i(x_i),$$ and multiplication by the unit
$b_i^m$ preserves the valuation. In the translation case we have
$$z_i(\mu_i^m(x_i))=z_i(x_i)+m,$$ and adding an integer to a number
of negative valuation preserves its valuation as well.
\end{proof}

\section{Changing one coordinate of a dense orbit}\label{sec:dense-orbits}
In this section we show how to change one coordinate of the starting
point to meet a height condition while keeping the orbit Zariski dense.
We begin with the following two lemmas.

\begin{lemma}\label{lem:commuting-density}
Let $f$ be an endomorphism of $X=(\PP^1)^d$, and let $D:X\to X$
be a finite surjective morphism commuting with $f$. Then a point
$P\in X(\Qbar)$ has dense $f$-orbit if and only if $D(P)$ does.
\end{lemma}

\begin{proof}
Since $D$ commutes with $f$, we have
\[
 \OO_f(D(P))=D(\OO_f(P)).
\]
If $\OO_f(P)$ is dense, its image is dense because $D$ is
surjective. If $\OO_f(P)$ is not dense, let $Z=\overline{\OO_f(P)}$.
Since $D$ is finite, $D(Z)$ is closed and
$$\dim D(Z)=\dim Z<d.$$ Thus $\OO_f(D(P))$ is contained in
the proper closed subset $D(Z)$.
\end{proof}

\begin{lemma}\label{lem:special-commuting}
For every special $A\in K(z)$  of degree $n\ge2$, there is a rational map
$B\in K(z)$ commuting with $A$ such that $\deg B>1$ and
$\gcd(\deg B,n)=1$.
\end{lemma}

\begin{proof}
Suppose that $$A=\pi\circ p_e\circ\pi^{-1},$$ where $\pi$ is a
M\"obius transformation over $\Qbar$ and $p_e(z)=z^e$ with $e=\pm n$.
For any integer $m\ge2$, let $p_m(z)=z^m$ and put
\[
 B=\pi\circ p_m\circ\pi^{-1}.
\]
Since $p_m$ commutes with $p_e$, the map $B$ commutes with $A$.

It remains to choose $m$ so that $B$ is defined over $K$ and
$m$ is prime to $n$. For $\sigma\in\Gal(\Qbar/K)$, the equality
\[
 A=\pi\circ p_e\circ\pi^{-1}
  =\pi^\sigma\circ p_e\circ(\pi^\sigma)^{-1}
\]
implies that $\pi^\sigma=\pi\circ\eta$ for a M\"obius transformation
$\eta$ commuting with $p_e$. Such a transformation preserves
$\{0,\infty\}$ and hence has the form $\eta(z)=cz^{\pm1}$, where
$c^{e-1}=1$. Take $$m=1+n|e-1|.$$ Then $c^{m-1}=1$, so $\eta$
also commutes with $p_m$. Consequently,
\[
 B^\sigma
 =\pi\circ\eta\circ p_m\circ\eta^{-1}\circ\pi^{-1}
 =B.
\]
Thus $B\in K(z)$, and $\deg B=m$ is prime to $n$.

Now suppose that $$A=\mu^{-1}\circ(\varepsilon T_n)\circ\mu,$$
where $\mu$ is a M\"obius transformation over $\Qbar$ and
$\varepsilon=\pm1$. Take $m=2n+1$ and put
\[
 B=\mu^{-1}\circ T_m\circ\mu.
\]
Since $m$ is odd, the polynomial $T_m$ is odd. Therefore,
\[
 T_m(\varepsilon T_n(z))
 =\varepsilon T_m(T_n(z))
 =\varepsilon T_{mn}(z)
 =\varepsilon T_n(T_m(z)).
\]
Thus $T_m$ commutes with $\varepsilon T_n$, and hence
$B$ commutes with $A$.

To see that $B\in K(z)$, observe that every M\"obius transformation
commuting with $\varepsilon T_n$ fixes $\infty$ and permutes the
two finite postcritical points $-1$ and $1$. It is therefore either
$z\mapsto z$ or $z\mapsto -z$. Both commute with $T_m$ since $m$
is odd. Thus, arguing as in the power case, we conclude that $B$ is defined over $K$, and
$\deg B=2n+1$ is prime to $n$.

Finally, suppose that $A$ is a Latt\`es map. By
\cite[Theorem~3.1]{MilnorLattes}, there is an elliptic curve
$E$ over $\C$ with a quotient map
$$\pi:E\to E/\langle\rho\rangle=\PP^1,$$ where $\rho$ is a nontrivial
automorphism of finite order fixing the origin, such that $A$ lifts
to a morphism $L:E\to E$ commuting with $\rho$, that is,
\[
 A\circ\pi=\pi\circ L, \qquad L\circ\rho=\rho\circ L.
\]
Moreover, $L$ has the form $$L(P)=\alpha(P)+T,$$ where $\alpha:E\to E$ is an isogeny, so that $T=L(0)$. Since $\rho(0)=0$,
we have
\[
 \rho(T)=\rho(L(0))=L(\rho(0))=T.
\]
Hence $T$ belongs to the finite group $F=\ker(1-\rho)$
of points fixed by $\rho$.
In addition, the elliptic curve $E$ and the maps $\pi$, $\rho$, and $L$
may all be chosen over $\Qbar$, since for fixed degrees of
$\pi$ and $L$ and fixed order of $\rho$ their defining
conditions are algebraic over $\Qbar$.

Set \be \l{itf} m=1+n|F|\ee and let $[m]:E\to E$ denote multiplication by $m$. Since $[m]$ commutes with $\rho$, it induces a map $B$ on the same
quotient, giving the following commutative diagram 
\[
\begin{array}{ccccc}
 E & \xrightarrow{\ L\ } & E & \xrightarrow{\ [m]\ } & E \\[2pt]
 {\scriptstyle\pi}\big\downarrow && {\scriptstyle\pi}\big\downarrow
       && {\scriptstyle\pi}\big\downarrow \\[2pt]
 \PP^1 & \xrightarrow{\ A\ } & \PP^1
       & \xrightarrow{\ B\ } & \PP^1 .
\end{array}
\]
Since $|F|P=0$ for every $P\in F$, it follows from \eqref{itf} that 
$mP=P$ for every $P\in F$. In particular, $mT=T$. 
Thus $[m]$ commutes with $L$, so $B$ commutes with $A$.
Moreover, $\deg B=m^2$ is prime to $n$.

It remains to show that $B$ is defined over $K$. Fix
$\sigma\in\Gal(\Qbar/K)$.
Since $A^\sigma=A$, the uniqueness of the quotient cover
associated with a Latt\`es map
(see \cite[proof of Theorem~4.1 and Remark~4.2]{MilnorLattes})
implies that there exists an isomorphism of curves
$\iota:E^\sigma\to E$ such that
\begin{equation}\label{ss}
    \pi^\sigma=\pi\circ \iota.
\end{equation}
We claim that
\begin{equation}\label{st}
    \iota\circ[m]=[m]\circ \iota.
\end{equation}

Indeed,   by \eqref{ss}, the isomorphism $\iota$ carries the
$\langle\rho^\sigma\rangle$-orbit of $0$ onto the
$\langle\rho\rangle$-orbit of $S=\iota(0)$. The former consists of $0$
alone, so $\rho(S)=S$. Thus $S\in F$ and \be \l{ms} [m](S)=S.\ee
Put \be \l{byby} \psi(P)=\iota(P)-S.\ee Since $\psi(0)=0$, the isomorphism
$\psi:E^\sigma\to E$ is a group homomorphism. In particular,
$$\psi\circ[m]=[m]\circ\psi.$$ Thus, by \eqref{byby} and \eqref{ms}, we obtain
\[
 \iota([m](P))=\psi([m](P))+S=[m](\psi(P))+S
 =[m](\psi(P)+S)=[m](\iota(P)).
\]

Finally, for every $P\in E^\sigma$, it follows from
\eqref{ss} and \eqref{st} that
\[
 B^\sigma(\pi^\sigma(P))=\pi^\sigma(mP)
 =\pi(\iota(mP))=\pi(m\iota(P))=B(\pi^\sigma(P)).
\]
Since $\pi^\sigma$ is surjective, this yields $B^\sigma=B$. Thus, $B\in K(z)$.
\end{proof}

Let $A\in K(z)$ have degree $n\ge2$. If $u\in\PP^1(K)$ is
not preperiodic, put
\[
 \widehat h_{\min,A}(u)
 =\min_{v\in\OO_A^{\grand}(u;K)}\hh_A(v).
\]
This minimum exists and is positive by Northcott's theorem and
the characterization of preperiodic points as points where $\hh_A$ vanishes. 

We now prove the main result of this section.

\begin{theorem}\label{prop:replace-coordinate} 
Let $f=(A_1,\ldots,A_d)$ be a split endomorphism of $(\PP^1_K)^d$.
Assume that $P=(p_1,\ldots,p_d)\in(\PP^1)^d(K)$ has dense $f$-orbit
and that the index $j$, $1\leq j\leq d,$ satisfies $\deg A_j\ge2$.
Then for every $T>0$ one can replace $p_j$ by a point $u\in\PP^1(K)$
such that the resulting tuple still has dense $f$-orbit and
$\hh_{A_j}(u)=\widehat h_{\min,A_j}(u)>T$.
\end{theorem}

\begin{proof}
Without loss of generality, we may assume that $j=d$. Write
$A=A_d$, $n=\deg A$, and $P(t)=(p_1,\ldots,p_{d-1},t)$.
We start by observing that if $v\sim_A w$, then $P(v)$ has dense $f$-orbit
if and only if $P(w)$ does.

Indeed, for each $k\ge0$, the formula
\[
 D_k(x_1,\ldots,x_d)=(x_1,\ldots,x_{d-1},A^k(x_d))
\]
defines a finite surjective morphism commuting with $f$. The equality $A^a(v)=A^b(w)$ for some $a,b\ge0$ implies  that 
\[
 D_a(P(v))=P(A^a(v))=P(A^b(w))=D_b(P(w)).
\]
Suppose that $P(v)$ has dense $f$-orbit. Then, by
Lemma~\ref{lem:commuting-density} applied to $D_a$, the point
$D_a(P(v))$ has dense $f$-orbit. Since this point equals
$D_b(P(w))$, the converse implication in the same lemma, applied
to $D_b$, shows that $P(w)$ has dense $f$-orbit as well.

The above shows that to prove the theorem it suffices to find $t\in\PP^1(K)$ such that $P(t)$ has dense
$f$-orbit and $\widehat h_{\min,A}(t)>T$, and then 
choose $u\in\OO_A^{\grand}(t;K)$ attaining this minimum.
In this case, $$\hh_A(u)=\widehat h_{\min,A}(u)>T,$$ and $P(u)$ has
dense $f$-orbit because $u\sim_A t$.

Suppose first that $A$ is special. Take the commuting map $B\in K(z)$
from Lemma~\ref{lem:special-commuting} and put $e=\deg B$. Since $B\in K(z)$, we have $B^k(p_d)\in\PP^1(K)$ for every $k\ge0$.
For each $k\ge0$, consider the finite surjective morphism
\[
 \Phi_k(x_1,\ldots,x_d)=(x_1,\ldots,x_{d-1},B^k(x_d))
\]
 commuting with $f$. By
Lemma~\ref{lem:commuting-density}, the point
 $$\Phi_k(P)=P(B^k(p_d))$$  has dense $f$-orbit. On the other hand, by
Lemma~\ref{lem:semiconj},
\[
 \hh_A(B^k(p_d))=e^k\hh_A(p_d)>0.
\]
Since the heights of two points in the same nonpreperiodic grand orbit
have ratio in $n^{\ZZ}$ by \eqref{eq:height-scaling}, and $e$ is prime to $n$, the points $B^k(p_d)$ lie in
distinct grand orbits. Since, by Northcott's theorem, only finitely
many points $v\in\PP^1(K)$ satisfy the condition $0<\hh_A(v)\le T$,  only finitely many nonpreperiodic $K$-rational grand
orbits of $A$ have minimum canonical height at most $T$.
Thus, for all sufficiently large $k$, we may take $t=B^k(p_d)$,
since $P(t)$ has dense $f$-orbit and $\widehat h_{\min,A}(t)>T$. 

Now suppose that $A$ is non-special. Group the coordinates according
as the corresponding maps have degree one, are special of degree at
least two, or are non-special of degree at least two. Let $s$ be the
number of nonempty groups. For $1\le i\le s$, let $X_i$ be the
product of the coordinate factors in the $i$th group and let
$\pi_i$ be the projection onto $X_i$. 
We use the following decomposition, which Bell, Ghioca and Tucker
\cite[p.~967]{BGT} attribute to Medvedev \cite{Med07}. Every irreducible $f$-periodic
subvariety $V$ is the product of its projections onto these groups:
\be \l{dis} 
 V=\pi_1(V)\times\cdots\times\pi_s(V).
\ee

This result implies that a point has dense $f$-orbit whenever its
projection onto each $X_i$ has dense $f_I$-orbit, where $I$ is the
set of coordinate indices defining $X_i$. The argument is the same
as in the proof of Theorem~\ref{prop:density}, with projections onto
the $X_i$ in place of projections onto pairs of coordinates.
Indeed, if the $f$-orbit were not dense, some iterate would lie in
a proper irreducible periodic subvariety $V$ by Lemma~\ref{lem:closure}.
 If $\pi_i(V)=X_i$ for every $i$, 
equality \eqref{dis} would give $V=X_1\times\cdots\times X_s$, contrary to the
choice of $V$. Thus $\pi_i(V)$ is proper in $X_i$ for some $i$.  The
projected orbit on this $X_i$ would then have a tail contained in
the union of the finitely many forward images of $\pi_i(V)$, all
of which are closed and proper. This contradicts its density.

Replacing $p_d$ by $t$ changes only the last group. On each of the other nonempty groups, the projected orbit is unchanged and hence is dense. Within the last group, every pair
of coordinates not involving $p_d$ also has dense orbit for the same
reason. To ensure that $P(t)$ has dense $f$-orbit, it therefore suffices,
by the first assertion of Theorem~\ref{prop:density}, to choose $t$
of positive canonical height so that each pair $(p_i,t)$ in this
group has dense $(A_i,A)$-orbit. By the height criterion of the same theorem applied to each pair
$(p_i,t)$, these pairs have dense orbits if $\hh_A(t)$ avoids
the classes
\[
 \gamma_{id}\hh_{A_i}(p_i)\,r(n)^{\ZZ},
 \qquad \{i,d\}\in\mathcal I.
\]

To ensure that $\widehat h_{\min,A}(t)>T$, we must also avoid the
finitely many nonpreperiodic $K$-rational grand orbits of $A$ with
minimum height at most $T$. If $c$ is the minimum height of such
an orbit, then every point in it has canonical height in
$c\,n^{\ZZ}$ by \eqref{eq:height-scaling}. Since $n$ is a power
of $r(n)$, we have $$c\,n^{\ZZ}\subseteq c\,r(n)^{\ZZ},$$ 
so it is enough to require that $\hh_A(t)$ avoids
the classes $c\,r(n)^{\ZZ}$ for each such $c$. 
Lemma~\ref{cor:avoid-classes} gives a positive integer $t$ whose
canonical height is positive and avoids all these classes. Then
$P(t)$ has dense $f$-orbit and $\widehat h_{\min,A}(t)>T$,
as required.
\end{proof}

\section{Proof of the main theorem}\label{sec:all-endomorphisms}

In this section we prove Theorem~\ref{thm:all-endomorphisms}.
We begin by reducing to the case of a split endomorphism.

\begin{proposition}\label{prop:iterate}
Let $f:X\to X$ be a finite surjective $K$-endomorphism of
$X=(\PP^1_K)^d$. For $g=f^N$ with $N\ge1$ and a proper closed subset $Y\subsetneq X_{\Qbar}$, put \linebreak 
$W=\bigcup_{i=0}^{N-1} f^i(Y)$. If $P\in X(K)$ has dense $g$-orbit
and $\OO_g^{\grand}(P;K)\cap W=\varnothing$, then it has dense
$f$-orbit and $\OO_f^{\grand}(P;K)\cap Y=\varnothing$.
\end{proposition}

\noindent{\it Proof.}
The $f$-orbit of $P$ is dense
because it contains the dense $g$-orbit of $P$. 
Suppose that some $Q\in Y\cap X(K)$ belongs to the $f$-grand
orbit of $P$, so that \be \l{ab} f^a(Q)=f^b(P)\ee for some $a,b\ge0$.
Choose $r\ge0$ and $0\le i<N$
so that $$b+r=N\ell \qquad {\rm and} \qquad a+r=Nk+i.$$ Together with \eqref{ab}, these equalities give
\[
 g^k(f^i(Q))=f^{a+r}(Q)=f^{b+r}(P)=g^\ell(P).
\]
Thus $f^i(Q)\sim_g P$. Since $f$ is defined over $K$, we have $f^i(Q)\in X(K)$,
and $$f^i(Q)\in f^i(Y)\subseteq W.$$  Hence
$$f^i(Q)\in\OO_g^{\grand}(P;K)\cap W,$$ contrary to the assumption. \qed

\begin{proof}[Proof of Theorem~\ref{thm:all-endomorphisms}]
An endomorphism of $X=(\PP^1_K)^d$
with a Zariski dense forward orbit is necessarily dominant,
and every dominant endomorphism of $(\PP^1)^d$ acts
coordinatewise up to a permutation of the factors
(see, for example, \cite[Appendix~B]{XieZD}).
Thus $f$ is finite and $f^N$ is split for some $N\ge1$. The given dense forward
$f$-orbit is a finite union of forward $f^N$-orbits, so one of
them is dense by irreducibility of $X$.
It follows therefore from Proposition~\ref{prop:iterate} that it
is enough to prove the theorem for split endomorphisms $f$. Indeed, since $f$ is finite, for every proper closed subset
$Y\subsetneq X_{\Qbar}$ the set $W$ of Proposition~\ref{prop:iterate}
is again a proper closed subset of $X_{\Qbar}$. Assuming the theorem for split endomorphisms, we thus obtain
a point $P\in X(K)$ with dense $f^N$-orbit such that
$$\OO_{f^N}^{\grand}(P;K)\cap W=\varnothing.$$ 
Proposition~\ref{prop:iterate} then gives the desired conclusion
for $f$ and $Y$.

From now on, assume that $f$ is split. Fix a proper closed subset $Y\subsetneq X_{\Qbar}$. By hypothesis,
there is a point $P_0\in X(K)$ with dense $f$-orbit. Write
\[
 f=(\mu_1,\ldots,\mu_s,A_1,\ldots,A_r),\qquad
 P_0=(a_1,\ldots,a_s,p_1,\ldots,p_r),
\]
where the $\mu_\ell$ have degree one and the $A_j$ have degrees
$n_j\ge2$, ordered so that $n_1\le\cdots\le n_r$.
Put $\mu=(\mu_1,\ldots,\mu_s)$. Each $\mu_\ell$ has infinite
order since the orbit of $a_\ell$ under $\mu_\ell$ is infinite.

Suppose first that $r=0$. Choose a nonzero form $F_0$ vanishing
on $Y$. By Lemma~\ref{lem:linear-avoid}, there is a point
$x=(x_1,\ldots,x_s)\in\QQ^s$ such that 
\begin{equation}\label{ebe} \mu_\ell(x_\ell)\ne x_\ell, \quad 1\le\ell\le s, \qquad 
 F_0(\mu^m(x))\ne0, \quad m\in\ZZ.   
\end{equation} 
Since $f=\mu$ is an automorphism, we have
\[
 \OO_f^{\grand}(x;K)=\{\mu^m(x):m\in\ZZ\}.
\]
Thus $$\OO_f^{\grand}(x;K)\cap Y=\varnothing$$ by \eqref{ebe}.

The point $x$ also has dense $f$-orbit. Indeed, in coordinates
where $\mu_\ell$ is a scaling or a translation, the commuting scalings or translations act transitively on the points
not fixed by $\mu_\ell$. 
Thus in each coordinate we can send the corresponding coordinate
of $P_0$ to $x_\ell$ by an automorphism $\varphi_\ell$ commuting with $\mu_\ell$.
The product $\varphi=(\varphi_1,\ldots,\varphi_s)$ sends $P_0$ to
$x$ and commutes with $f$. Since $P_0$ has dense $f$-orbit, Lemma~\ref{lem:commuting-density}
implies that $x=\varphi(P_0)$ also has dense $f$-orbit. This proves the theorem when $r=0$.

Assume now that $r\ge1$. We first consider the case $s\ge1$.
Apply part~\textup{(i)} of Theorem~\ref{lem:height-avoid} to $Y$,
and let $F_0$ be the resulting form on the first $s$ factors and
$C$ the constant in the height bounds for the remaining coordinates.
We start by  replacing $(a_1,\ldots,a_s)$ by a point
$x=(x_1,\ldots,x_s)\in\QQ^s$ chosen by
Lemma~\ref{lem:linear-avoid} so that \eqref{ebe} holds.
The resulting point $(x,p_1,\ldots,p_r)$ still has dense $f$-orbit
by the same argument as in the case $r=0$.
Indeed, we can send each $a_\ell$ to $x_\ell$ by an automorphism
commuting with $\mu_\ell$. Their product, extended by the identity
on the last $r$ factors, commutes with $f$ and sends $P_0$ to
$(x,p_1,\ldots,p_r)$.

We now turn to the nonlinear coordinates. We will first use
Theorem~\ref{prop:replace-coordinate} to replace $p_1$ while
preserving density. To choose the height threshold $T$ in that
theorem, we first estimate the sum of the coordinate heights
along the forward $\mu$-orbit of $x$.  
Since $\deg\mu_\ell=1$, equality \eqref{eq:height-functoriality} gives
$$h(\mu_\ell(t))\le h(t)+c_\ell$$ for some constant $c_\ell$
independent of $t$. Applying this bound $m\geq 0$ times gives
\[
 h(\mu_\ell^m(x_\ell))\le h(x_\ell)+m c_\ell, \qquad 1\le \ell \le s.
\]
Since $n_1\ge2$, there is therefore a constant $D\ge1$ such that
\be \l{ineq} 
 1+\sum_{\ell=1}^s h(\mu_\ell^m(x_\ell))
 \le 1+\sum_{\ell=1}^s h(x_\ell)+m\sum_{\ell=1}^s c_\ell\le D n_1^m, 
 \qquad m\ge0.
\ee

We now change the coordinates $p_1,p_2,\dots,p_r$ as follows. First, apply Theorem~\ref{prop:replace-coordinate} with $T=CD$
to the coordinate $p_1$ of $(x,p_1,\ldots,p_r)$. It gives a point
$(x,u_1,p_2,\ldots,p_r)$ with dense $f$-orbit such that
\be \l{mul} 
 \hh_{A_1}(u_1)=\widehat h_{\min,A_1}(u_1)>CD.
\ee
Then, for $j=2,\ldots,r$, iterate $p_j$ under $A_j$ until its value
$u_j$ satisfies
\begin{equation}\label{eq:grand-orbit-separation}
 \hh_{A_j}(u_j)>C\left(D+\sum_{i<j}\hh_{A_i}(u_i)\right).
\end{equation}
This is possible because $\hh_{A_j}(p_j)>0$ and each iteration
multiplies the height by $n_j$.
For each $j=2,\ldots,r$, the map acting by the chosen iterate
of $A_j$ in the $j$th nonlinear coordinate and by the identity
on all other coordinates is finite and surjective and commutes
with $f$. By Lemma~\ref{lem:commuting-density}, each such map
preserves density of the $f$-orbit. Thus the resulting point
$P=(x,u_1,\ldots,u_r)\in X(K)$ has dense $f$-orbit.

It remains to show that the $K$-rational grand orbit of $P$ is
disjoint from $Y$. Take $$Q=(y_1,\ldots,y_s,v_1,\ldots,v_r)\in\OO_f^{\grand}(P;K)$$ with  
 $f^b(Q)=f^c(P)$ for some $b,c\ge0$. Putting $m=c-b$, we obtain
\begin{equation}\label{shift}
 y_\ell=\mu_\ell^m(x_\ell),\quad 1\le\ell\le s,
\end{equation}
and 
\begin{equation}\label{eq:grand-orbit-shift}
 \hh_{A_j}(v_j)=n_j^m\hh_{A_j}(u_j),\quad 1\le j\le r.
\end{equation}
Furthermore, since $v_1\sim_{A_1}u_1$ and $u_1$ has least canonical height
in its $K$-rational grand orbit, we have
\[
\hh_{A_1}(v_1)\ge\hh_{A_1}(u_1)>0,
\]
implying that $m\ge0$ by \eqref{eq:grand-orbit-shift} (cf.~\cite[p.~866]{PS}). 

For $2\le j\le r$, multiplying \eqref{eq:grand-orbit-separation}
by $n_j^m$ gives
\be \l{qen} 
 n_j^m\hh_{A_j}(u_j)>
 C\left(Dn_j^m+\sum_{i<j}n_j^m\hh_{A_i}(u_i)\right).
\ee
This last inequality also holds for $j=1$, since the sum is then
empty and the inequality follows from  \eqref{mul}.

By \eqref{eq:grand-orbit-shift}, the left-hand side of \eqref{qen} equals
$\hh_{A_j}(v_j)$. To estimate the right-hand side, we observe that since $m\ge0$ and $n_1\le n_j$, it follows from  \eqref{ineq} and \eqref{shift} that 
\[
 Dn_j^m\ge Dn_1^m
 \ge 1+\sum_{\ell=1}^s h(\mu_\ell^m(x_\ell))
 =1+\sum_{\ell=1}^s h(y_\ell).
\] 
For each $i<j$, we likewise have $n_j^m\ge n_i^m$, so
\[
 n_j^m\hh_{A_i}(u_i)\ge n_i^m\hh_{A_i}(u_i)=\hh_{A_i}(v_i).
\]
Substituting these lower bounds for $Dn_j^m$ and
$n_j^m\hh_{A_i}(u_i)$ in \eqref{qen} gives
\[
 \hh_{A_j}(v_j)>
 C\left(1+\sum_{\ell=1}^s h(y_\ell)
          +\sum_{i<j}\hh_{A_i}(v_i)\right),
 \qquad 1\le j\le r.
\]
Since $x$ was chosen to satisfy \eqref{ebe} for the present
form $F_0$, we have $F_0(y_1,\ldots,y_s)\ne0$  by
\eqref{shift}. Part~\textup{(i)} of Theorem~\ref{lem:height-avoid}
therefore gives $Q\notin Y$.

Finally, suppose that $s=0$. Set $D=1$ and let $C$ be the constant
given by part~\textup{(ii)} of Theorem~\ref{lem:height-avoid} for $Y$.
Apply Theorem~\ref{prop:replace-coordinate} with $T=CD=C$ to the
first coordinate of $P_0=(p_1,\ldots,p_r)$ to obtain \eqref{mul}.
Then, for $2\le j\le r$, iterate $p_j$ under $A_j$ as above to
obtain \eqref{eq:grand-orbit-separation}. As before, the resulting
point $P=(u_1,\ldots,u_r)\in X(K)$ has dense $f$-orbit.

Now let $Q=(v_1,\ldots,v_r)\in\OO_f^{\grand}(P;K)$.
By the minimality of $\hh_{A_1}(u_1)$ in its $K$-rational grand
orbit, the shift $m$ in \eqref{eq:grand-orbit-shift} is again
nonnegative, implying that $n_j^m\ge n_i^m$ for $i<j$.
Arguing as before,
we obtain
\[
 \hh_{A_j}(v_j)>
 C\left(1+\sum_{i<j}\hh_{A_i}(v_i)\right),
 \qquad 1\le j\le r.
\]
Part~\textup{(ii)} of Theorem~\ref{lem:height-avoid} now gives
$Q\notin Y$, as required.
\end{proof}

We conclude with a discussion of the hypothesis 
$X_f^{\dense}(K)\ne\varnothing$ in
Theorem~\ref{thm:all-endomorphisms}. Suppose that $f=(A_1,\ldots,A_d)$ is a split endomorphism
and that each $A_i$ has degree at least two.
Zhang's dense orbit conjecture
\cite[Conjecture~4.1.6]{Zhang}, in the more general form
proposed by Medvedev and Scanlon
\cite[Conjecture~7.14]{MS} (see also \cite{ABR}),
implies in this setting that there {\it always} exists a point in
$(\PP^1(\Qbar))^d$ with a Zariski dense forward orbit. 
The existence of such a point was proved by Xie and Tucker in
\cite[Appendix~B]{XieZD}.
A natural question is whether such a point can be chosen over
$K$ itself. Medvedev and Scanlon
\cite[Theorem~7.16]{MS} proved that this is possible when all
the $A_i$ are polynomials. For $d=2$ and arbitrary non-special
rational functions $A_1,A_2$, the same conclusion was obtained
in \cite[Theorem~5.3]{PakInv}. Moreover, in the diagonal case
$A_1=A_2$, the proof shows that such a point can be chosen
with positive integer coordinates.

The following theorem extends the result of
\cite[Theorem~5.3]{PakInv} to arbitrary dimension and
strengthens it by requiring the coordinates to be
positive integers.

\begin{theorem}\label{thm:integer-points}
Let $A_1,\ldots,A_d\in K(z)$ be non-special rational functions of degree
at least two, and let $f=(A_1,\ldots,A_d)$. Then there exist positive
integers $a_1,\ldots,a_d$ such that the point $(a_1,\ldots,a_d)$ has a
Zariski dense forward $f$-orbit. 
\end{theorem}

\begin{proof}
Let $\mathcal I$ and $\gamma_{ij}$ be as in Theorem~\ref{prop:density}.
We choose $a_1,\ldots,a_d$ successively. By
Lemma~\ref{cor:avoid-classes}, there is a positive integer $a_1$ with
$\hh_{A_1}(a_1)>0$. Suppose that $j\ge2$ and that $a_1,\ldots,a_{j-1}$
have already been chosen. Let $S_j$ be the set of the numbers
$\gamma_{ij}\hh_{A_i}(a_i)$ with $i<j$ and $\{i,j\}\in\mathcal I$.
For every such $i$ we have $n_i=n_j$ by Theorem~\ref{prop:mixed-curves},
and hence $r(n_i)=r(n_j)$. Applying Lemma~\ref{cor:avoid-classes} to
$A_j$, $r=r(n_j)$, and $S=S_j$, we obtain a positive integer $a_j$
such that
\[
 \hh_{A_j}(a_j)>0
 \qquad\text{and}\qquad
 \hh_{A_j}(a_j)\notin\gamma_{ij}\hh_{A_i}(a_i)\,r(n_i)^{\ZZ}
\]
for every $i<j$ with $\{i,j\}\in\mathcal I$. Thus the point
$P=(a_1,\ldots,a_d)$ satisfies \eqref{eq:forbidden} for every
$\{i,j\}\in\mathcal I$ with $i<j$, and therefore has a Zariski dense
$f$-orbit by Theorem~\ref{prop:density}.
\end{proof}

\end{document}